\documentclass[11pt,reqno]{amsart}

\usepackage[T1]{fontenc}
\usepackage{lmodern}
\usepackage{mathtools,amssymb}
\usepackage{mathrsfs}
\usepackage[hidelinks]{hyperref}
\usepackage[capitalise,nameinlink,noabbrev]{cleveref}
\usepackage{tikz-cd}

\newcommand{\QQ}{\mathbb{Q}}
\newcommand{\CC}{\mathbb{C}}
\newcommand{\vir}{\mathrm{vir}}
\newcommand{\cl}{\mathrm{cl}}
\newcommand{\res}{\mathrm{Res}}
\newcommand{\rk}{\mathrm{rk}}
\newcommand{\id}{\mathrm{id}}

\DeclareMathOperator{\ct}{CT}
\DeclareMathOperator{\coeff}{Coeff}
\DeclareMathOperator{\diag}{diag}

\DeclareMathOperator{\Gr}{Gr}

\DeclareMathOperator{\Hom}{Hom}
\DeclareMathOperator{\usp}{Sp_{2\ell}}
\newcommand{\hilb}[2]{{#1}^{[#2]}}

\newcommand{\cal}[1]{\mathcal{#1}}
\newcommand{\bb}[1]{\mathbb{#1}}
\newcommand{\mf}[1]{\mathbf{#1}}

\theoremstyle{plain}
\newtheorem{theorem}{Theorem}[section]
\newtheorem{lemma}[theorem]{Lemma}
\newtheorem{proposition}[theorem]{Proposition}

\newtheorem{conjecture}[theorem]{Conjecture}

\theoremstyle{definition}

\theoremstyle{remark}
\newtheorem{remark}[theorem]{Remark}
\numberwithin{equation}{section}
\crefname{equation}{}{}
\Crefname{equation}{}{}

\newif\ifmanuscriptcites
\AddToHook{cmd/cite/before}{\global\manuscriptcitestrue}
\AddToHook{cmd/nocite/before}{\global\manuscriptcitestrue}

\title{The G\"ottsche--Mellit Conjecture via Wall-Crossing}
\author{Wei-Ping Li, Wanmin Liu, Zhongyi Shi}
\date{}

\begin{document}
\begin{abstract}
We prove G\"ottsche and Mellit's conjectural product formula for the
universal series associated with \(K_S^2\) in the refined Verlinde and
Segre formulas for Hilbert schemes of points on a surface \(S\).
We use wall-crossing for perverse coherent sheaves to compute the
blowup factor for the generating series of tautological Chern integrals.
\end{abstract}
\maketitle

\section{Introduction}
\label{sec:introduction}

Let \(S\) be a smooth projective complex surface and \(S^{[n]}\) the
Hilbert scheme of \(n\) points on \(S\). Segre integrals on \(S^{[n]}\)
arise naturally in the study of secant varieties~\cite{ES96,lehnChernClassesTautological1999a}.
For \(n\geq2\), suppose that a very ample line bundle \(L\) separates all subschemes of
length \(n\). The linear spans of these subschemes sweep out the secant
variety \(\Sigma_n\) of the embedding defined by \(L\). If the natural
map \(\varphi\colon\mathbb P(L^{[n]})\to\Sigma_n\) is generically finite,
the projective bundle formula gives
\[
 \int_{S^{[n]}}s_{2n}(L^{[n]})=\deg(\varphi)\deg(\Sigma_n).
\]

Lehn~\cite{lehnChernClassesTautological1999a} conjectured a closed formula for the generating series
of these integrals. Marian, Oprea and Pandharipande~\cite{MOP17} proved
it for \(K\)-trivial surfaces. Working on the blowup of a \(K3\) surface
at a point, Voisin~\cite{Voisin19} reduced the general case to the
vanishing of two families of coefficients in Lehn's conjectural series.
Marian, Oprea and Pandharipande~\cite{marianCombinatoricsLehnsConjecture2019} and, independently, Szenes
and Vergne proved these vanishings~\cite[Corollary~1.6 and the discussion
following it]{Voisin19}. The blowup of a \(K3\) surface is also central
to the calculation in~\cite{MOP22}.

For a class \(\gamma\in K^0(S)\) of rank \(k\), consider the Chern series
\[
 I^C_{S,\gamma}(x)=\sum_{n\geq0}x^n
   \int_{S^{[n]}}c_{2n}(\gamma^{[n]}).
\]
By the universality theorem
of Ellingsrud, G\"ottsche and Lehn~\cite{ellingsrudCobordismClassHilbert1999}, there are five series
\(A_i=A_i(x)\) depending only on \(k\) such that, in the notation
of~\cite[p.~2]{gottscheRefinedVerlindeSegre2026},
\[
 I^C_{S,\gamma}(x)=
 A_0^{c_2(\gamma)}A_1^{\chi(\det\gamma)}A_2^{\chi(\mathcal O_S)/2}
 A_3^{c_1(\gamma)K_S-K_S^2/2}A_4^{K_S^2}.
\]
Marian, Oprea and Pandharipande~\cite{MOP22} determined the first three
series in all ranks by working on \(K3\) surfaces, where the last two
exponents vanish. Yuan~\cite{Yuan24} determined the full Segre series for
classes of rank zero on arbitrary surfaces.

A second approach to \(A_3\) and \(A_4\) comes from determinant line
bundles. For \(\beta\in K^0(S)\), consider the Verlinde series
\[
 I^V_{S,\beta}(t)=\sum_{n\geq0}t^n
  \chi\bigl(S^{[n]},\det(\beta^{[n]})\bigr).
\]
Motivated by Le Potier's strange duality conjecture~\cite{LP05},
Johnson~\cite{johnsonUniversalSeriesHilbert2020} conjectured a correspondence between the Chern
series in rank \(k\) and the Verlinde series in rank \(k-1\).
Marian, Oprea and Pandharipande~\cite{marianCombinatoricsLehnsConjecture2019} made the change of variables
explicit. G\"ottsche and Mellit~\cite[(1.2) and Corollary~1.2]{gottscheRefinedVerlindeSegre2026} proved the Segre--Verlinde
correspondence in all ranks by realizing \(I^C_{S,\gamma}\) and
\(I^V_{S,\gamma-\mathcal O_S}\) as specializations of a single
\(K\)-theoretic series. In particular, the change of variables identifies
\(A_3\) and \(A_4\) with their Verlinde counterparts.

G\"ottsche and Mellit computed \(A_3\) and conjectured a product formula
for \((A_4A_3^{k-1})^8\), motivated by blowup formulas for moduli spaces
of higher-rank sheaves~\cite{GK22,Got24}. Cavey~\cite{Cavey24} gave a
combinatorial formula for Verlinde numbers on
\(\mathbb P^1\times\mathbb P^1\) which determines \(A_4\) coefficient by
coefficient via the correspondence.

We obtain a finite product for \(A_4\) by blowing up a point \(o\in S\).
Let \(\pi\colon\widehat S\to S\) denote the blowup. Replacing
\((S,\gamma)\) by \((\widehat S,\pi^*\gamma)\) decreases \(K_S^2\) by
one and preserves \(c_1(\gamma)K_S\) and the first three exponents. Hence
\[
 \frac{I^C_{\widehat S,\pi^*\gamma}(x)}{I^C_{S,\gamma}(x)}
 =\frac{A_3(x)^{1/2}}{A_4(x)}.
\]
This ratio depends only on \(k\). For \(k\geq3\) we take
\(\gamma=\mathcal O_S^{\oplus k}\) and set
\[
 Z_{S,k}=\sum_{n\geq0}x^n\int_{S^{[n]}}c(\mathcal O_S^{[n]})^k.
\]

\begin{theorem}[Blowup formula]\label{thm:blowup}
Let \(k\geq3\), put \(m=k-2\), and set \(x=-y(1-(m+1)y)^m\).
Let \(\rho_1,\ldots,\rho_m\) be the small roots in
\(y^{1/m}\mathbb C[[y^{1/m}]]\) of
\[
 \rho^m(1+y\rho)^k=y(1+\rho)^k.
\]
Then
\[
 \frac{Z_{\widehat S,k}}{Z_{S,k}}
   =\prod_{1\leq i\leq j\leq m}(1-y\rho_i\rho_j)^{-1}.
\]
Here the small root means $\rho_i$ tends to $0$ as $y$ tends to $0$, in contrary to those roots tend to $\infty$ as $y\to0$.
\end{theorem}

In Section~2 we deduce G\"ottsche and Mellit's product formula
\cite[Conjecture~2]{gottscheRefinedVerlindeSegre2026} from \cref{thm:blowup}.
To prove the theorem, we use the two
projections from the incidence variety in Nakajima
and Yoshioka's construction~\cite{nakajimaPerverseCoherentSheaves2010}. %
Together with Zhao's description of the higher chambers~\cite{zhaoHilbertSchemesBlowing2024},
this reduces the calculation to an integral of characteristic polynomials
over a compact symplectic group. Symplectic representation theoretic tools give the product in \cref{thm:blowup}.

\subsection*{AI disclosure}
ChatGPT provided an initial proof. The third author subsequently
devised a strategy that substantially simplified the original
argument. The proof was then reorganized and rewritten by the authors.

\subsection*{Acknowledgments}
The third author is grateful to Yu Zhao and Qingyuan Jiang for explaining to him the derived Grassmannian description of the moduli spaces appearing in this paper and the corresponding pushforward formula.

\section{The G\"ottsche--Mellit Conjecture}
\label{sec:GM_conjecture}

We recall the G\"ottsche--Mellit conjecture \cite[Conjecture~2]{gottscheRefinedVerlindeSegre2026}. Let $\gamma\in K^0(S)$ be a class in the Grothendieck group of vector bundles on $S$ of rank $k$. By universality theorem in \cite{ellingsrudCobordismClassHilbert1999}, there are series $A_i(x)\in 1 + x\QQ[[x]]$ independent of $S$ but only depending on the rank of $\gamma$, such that
\begin{gather*}\label{eq:universality}
\sum_{n\geq 0}x^n
\int_{S^{[n]}}c_{2n}(\gamma^{[n]}) \\
=
A_0(x)^{c_2(\gamma)}
A_1(x)^{\chi(\det\gamma)}
A_2(x)^{\frac12\chi(\mathcal O_S)}
A_3(x)^{c_1(\gamma)K_S-\frac12K_S^2}
A_4(x)^{K_S^2}.
\end{gather*}

Let $m = k - 2 = \rk \gamma -2$ and make the change of variables $x = -y(1-(m+1)y)^{m}$. For $k\geq3$, by \cite[Corollary~1.2]{gottscheRefinedVerlindeSegre2026}, Conjecture 2 of G\"ottsche--Mellit is equivalent to the following statement:
\begin{conjecture}[G\"ottsche--Mellit]\label{conj:GM}
    For $m\geq 1$, let $\alpha_1,\ldots,\alpha_m$ be the small roots in $y^{1/m}\CC[[y^{1/m}]]$ of 
    \[
    \alpha^m = y(1 + \alpha + \cdots + \alpha^m)^2,
    \]
    then
    \begin{gather*}\label{eq:GM_conjecture}
      \bigl(A_4(x)A_3(x)^{m+1}\bigr)^8\\
    =\frac{(1-(m+1)^2y)^3}{(1-y)^{3(m+1)^2}}
    \left(
    \prod_{i,j=1}^{m}(1-\alpha_i\alpha_j)
    \prod_{\substack{1\leq i,j\leq m\\i\neq j}}
    (1-\alpha_i^{m+1}\alpha_j^{m+1})
    \right)^2.
    \end{gather*}
\end{conjecture}
Now we deduce \cref{conj:GM} from \cref{thm:blowup}. Let $\gamma = \cal O_S^{\oplus k}$, then we have
\[
Z_{S,k} = A_1(x)^{\chi(\cal O_S)} A_2(x)^{\frac12\chi(\cal O_S)} \left(\frac{A_4(x)}{\sqrt{A_3(x)}}\right)^{K_S^2}.
\]
Since
\[
\chi(\cal O_{\hat{S}}) = \chi(\cal O_S),\qquad K_{\hat{S}}^2 = K_S^2 - 1,
\]
it follows that
\[
\frac{Z_{\hat{S},k}}{Z_{S,k}} = \left(\frac{A_4(x)}{\sqrt{A_3(x)}}\right)^{-1}.
\]
Apply \cref{thm:blowup} to the above equation, we obtain
\[
A_4(x) = \sqrt{A_3(x)}\prod_{1\leq i\leq j\leq m} (1- y\rho_i\rho_j).
\]
Firstly, we show that two group of small roots $\{\rho_1,\ldots,\rho_m\}$ and $\{\alpha_1,\ldots,\alpha_m\}$ can be converted to each other. Consider
\[
\rho = \alpha (1 + \cdots + \alpha^m),\qquad \sigma = 1 + \cdots + \alpha^m,
\]
then we have
\[
\alpha^m = y\sigma^2, \qquad 1 + \rho = \sigma + \alpha^{m+1}, \qquad y\rho\sigma = \alpha^{m+1}.
\]
This implies that $(1+\rho) = (1 + y\rho)\sigma$, hence
\[
\rho^m(1+y\rho)^k = \alpha^m\sigma^m(1+y\rho)^k = y\sigma^k(1+y\rho)^k = y(1+\rho)^k.
\]
Conversely, there are 
\begin{equation}\label{eq:a2p_convertion}
\alpha = \rho\sigma^{-1},\qquad \alpha^{m+1} = y\rho\sigma,\qquad \sigma = \frac{1+\rho}{1+y\rho}.
\end{equation}
Next, we consider the following function
\begin{equation}\label{eq:auxiliary_function}
\mathfrak{F}(t) = \frac{t^m(1+ yt)^k - y(1+t)^k}{1-y t^2}.
\end{equation}
When $yt^2 = 1$, we have $yt = t^{-1}$, hence the numerator of $\mathfrak{F}(t)$ is $t^m(1+ t^{-1})^k -t^{-2}(1+t)^k = 0$. Thus $\mathfrak F$ is a polynomial of degree $2m$. By direct computation, we know that $t = \rho_i$ and $t = (y\rho_i)^{-1}$ for $i=1,\ldots,m$ are all roots of $\mathfrak{F}(t)$. Thus we have that the following quotient is a constant independent of $t$, denoted by $\kappa$:
\begin{equation}\label{eq:auxiliary_quotient}
\kappa = \frac{\mathfrak{F}(t)}{\prod_{i=1}^m (t-\rho_i)(1-y\rho_i t)}.
\end{equation}
Lastly, we are going to compute some necessay identities. By \cref{eq:a2p_convertion}, we have
\begin{gather*}
    \frac{1-\alpha_i\alpha_j}{1-y\rho_i\rho_j} 
    =
    \frac{\sigma_i + \rho_j}{\sigma_i(1+\rho_j)}
    ,\qquad
    \frac{1-\alpha_i^{m+1}\alpha_j^{m+1}}{1-y\rho_i\rho_j} 
    =
    \frac{1 + y\sigma_i\rho_j}{1 + y\rho_j}.
\end{gather*}
Take the product of these two identities along $j=1,\ldots,m$, we obtain
\begin{gather}\label{eq:GM_convertion_1}
    \prod_{j=1}^m \frac{(1-\alpha_i\alpha_j)(1-\alpha_i^{m+1}\alpha_j^{m+1})}{(1-y\rho_i\rho_j)^2} = \frac{\mathfrak{F}(-\sigma_i)}{\sigma_i^m\mathfrak{F}(-1)}.
\end{gather}
By using $\sigma = (1+y\rho)^{-1}(1+\rho)$, we have the following simplification
\begin{gather}\label{eq:GM_convertion_2}
    1-\sigma = \frac{\rho(y-1)}{1+y\rho},\quad
    1-y\sigma = \frac{1-y}{1+y\rho},\quad
    1-y\sigma^2 = \frac{(1-y)(1-y\rho^2)}{(1+y\rho)^2}.
\end{gather}
Then by \cref{eq:auxiliary_function,eq:GM_convertion_2}, we have
\begin{gather*}
    \mathfrak{F}(-\sigma) = \frac{(-1)^m\sigma^m(1-y\sigma)^k - y(1-\sigma)^k}{1-y\sigma^2} \\
    = \frac{(-1)^m(1-y)^{k-1}\sigma^m}{(1+y\rho)^m(1-y\rho^2)}
    \left(1-\frac{y\rho^k}{\sigma^m}\right)\\
    = \frac{\sigma^m\mathfrak{F}(-1)}{(1+y\rho)^m(1-y\rho^2)}
    \left(1-y^2\rho^2\sigma^2\right)\\
    = \sigma^m\mathfrak{F}(-1)
    \frac{1-\alpha^{2(m+1)}}{(1+y\rho)^m(1-y\rho^2)},
\end{gather*}
thus 
\begin{equation}\label{eq:GM_convertion_3}
\frac{\mathfrak{F}(-\sigma)}{\sigma^m\mathfrak{F}(-1)} = \frac{1-\alpha^{2(m+1)}}{(1+y\rho)^m(1-y\rho^2)}.
\end{equation}
Substitute into \cref{eq:GM_convertion_1} and take product along $1\leq i\leq m $, there is
\begin{equation}\label{eq:key_convertion_1}
\prod_{i,j}(1-\alpha_i\alpha_j)
\prod_{i\neq j}(1-\alpha_i^{m+1}\alpha_j^{m+1})=
\frac{\displaystyle\prod_{i\leq j}(1-y\rho_i\rho_j)^4}
{\displaystyle\prod_i(1+y\rho_i)^m(1-y\rho_i^2)^3}.
\end{equation}
Evaluating \cref{eq:auxiliary_quotient} at $t = 0, -1$, we get 
\begin{gather*}
    (-1)^{m+1}\frac{y}{\prod_{i=1}^m \rho_i} = \frac{(1-y)^{k-1}}{\prod_{i=1}^m (1+\rho_i)(1+y\rho_i)}\\
    \iff \prod_{i=1}^m \alpha_i = \frac{(-1)^{m+1}y}{(1-y)^{m+1}}\prod_{i=1}^m(1+y\rho_i)^2.
\end{gather*}
Following \cite[Corollary~1.3 and the proof of Proposition~1.4]{gottscheRefinedVerlindeSegre2026},
we obtain
\[
A_3^2(x) =\frac{(-1)^{m+1} y}
{(1-y)^{m+1}\prod_{i=1}^{m}\alpha_i}.
\]
The sign is determined by the leading term $(-1)^{m+1}y$ of $\prod_{i=1}^m\alpha_i(y)$.
It follows that
\begin{equation}\label{eq:A_3_convertion}
A_3(x) = \prod_{i=1}^m (1+y\rho_i)^{-1}.
\end{equation}
By definition equation of $\rho_i$ and evaluating $\kappa$ at $0,-1$, we have
\begin{equation}\label{eq:kappa_identity_1}
\kappa^2\prod_i(1+y\rho_i)^{2k}
=(1-y)^{(m+1)k}.
\end{equation}
By evaluating \cref{eq:auxiliary_quotient} at $\pm y^{-1/2}$, we have
\[
\begin{aligned}
\kappa^2\prod_i(1-y\rho_i^2)^2
&=(-y)^m\mathfrak F(y^{-1/2})\mathfrak F(-y^{-1/2})\\
&=(1-y)^{m+1}(1-(m+1)^2y).
\end{aligned}
\]
Cancelling the $\kappa^2$ in above two identities, we obtain
\begin{equation}\label{eq:key_convertion_2}
\prod_i (1-y\rho_i^2)^2 = \frac{1-(m+1)^2y}{(1-y)^{(m+1)^2}}\prod_i(1+y\rho_i)^{2k}
\end{equation}
Substitution of expression of $\kappa$ at $t=-1$ into \cref{eq:kappa_identity_1} gives
\begin{equation}\label{eq:last_identity_2}
    \prod_{j=1}^m(1+y\rho_j)^{2k}
    =
    (1-y)^{(m+1)m}\prod_{j=1}^m (1+\rho_j)^2(1+y\rho_j)^2.
\end{equation}
Finally, we can derive the G\"ottsche--Mellit conjecture from \cref{thm:blowup}. Applying \cref{thm:blowup} and \cref{eq:A_3_convertion}, there is
\[
\begin{aligned}
\left(A_4(x)A_3(x)^{m+1}\right)^8 
&= A_3(x)^{8m+12} \prod_{1\leq i\leq j\leq m}(1-y\rho_i\rho_j)^8 \\
&= \frac{\prod_{1\leq i\leq j\leq m}(1-y\rho_i\rho_j)^8}{\prod_{i=1}^m (1+y\rho_i)^{8m+12}}.
\end{aligned}
\]
By \cref{eq:key_convertion_1} and \cref{eq:key_convertion_2}, we get:
\[
\begin{aligned}
&\left(A_4(x)A_3(x)^{m+1}\right)^8\\
= &\left(\frac{\prod_i(1-y\rho^2_i)}{\prod_i (1+y\rho_i)^{k}}\right)^6
\left(\prod_{i,j}(1-\alpha_i\alpha_j)\prod_{i\ne j}(1-\alpha_i^{m+1}\alpha_j^{m+1})\right)^2\\
= &\frac{(1-(m+1)^2y)^3}{(1-y)^{3(m+1)^2}}
\left(\prod_{i,j}(1-\alpha_i\alpha_j)\prod_{i\ne j}(1-\alpha_i^{m+1}\alpha_j^{m+1})\right)^2.
\end{aligned}
\]
It remains to consider the cases $k=1,2$.
By \cite[Theorem 5.3]{ellingsrudCobordismClassHilbert1999}
and \cite[Corollary~1.2]{gottscheRefinedVerlindeSegre2026},
we have
\[
A_3(x)=B_3(t)=1,\qquad A_4(x)=B_4(t)=1.
\]
Since $r=k-1\in\{0,1\}$, both products in
\cite[Conjecture~2]{gottscheRefinedVerlindeSegre2026}
are empty and
\[
\frac{(1-r^2y)^3}{(1-y)^{3r^2}}=1.
\]
This completes the proof of the Göttsche--Mellit conjecture.

\section{Wall-crossing and Derived Grassmannian}
\label{sec:wall-crossing}

We recall the rank-one case of wall-crossing geometry of perverse coherent sheaves developed by Nakajima and Yoshioka\cite{nakajimaPerverseCoherentSheaves2010} and derived Grassmannian description of intermediate moduli spaces by Yu Zhao\cite{zhaoHilbertSchemesBlowing2024}.

Let $\pi:\hat{S}\to S$ be the blowup at $o\in S$, $i:C\hookrightarrow \hat S$ is the exceptional curve. A rank-one coherent sheaf $\cal E$ is called stable perverse conherent if and only if 
\[
\Hom(\cal E, \cal{O}_C(-1)) = 0
\] and $\pi_*\cal E$ is torsion-free. For $\ell \geq 0$, $\cal E$ is $\ell$-stable if $\cal E(-\ell C)$ is stable perverse coherent. Let $M^\ell(n)$ be the moduli space of $\ell$-stable coherent sheaves $\cal E$ such that
\[
\rk\cal E = 1,\qquad \det\cal E \simeq \cal O_{\hat{S}},\qquad c_2(\cal E) = n,
\]
then by results of Nakajima-Yoshioka,
\[
M^0(n) \simeq \hilb{S}{n},\qquad M^\ell(n)\simeq \hilb{\hat{S}}{n} \text{ for }\ell\gg 0.
\]

Let $\cal U_n$ be the universal sheaf on $\hilb{S}{n}\times S$, $i_o:\hilb{S}{n}\to \hilb{S}{n}\times S$ is the embedding $I\mapsto (I,o)$, then we define 
\[
\cal E_{o,n} = \bb L i_o^*\cal U_n.
\]
\cite[Theorem 4.1]{nakajimaPerverseCoherentSheaves2010} and \cite[Theorem 5.6]{zhaoHilbertSchemesBlowing2024} reveal that
\begin{equation}\label{eq:perverse_grass_isomorphism}
    M^\ell(n)
    \simeq \Gr_{\hilb{S}{n+\frac{\ell^2-\ell}{2}}}(\cal E_{o, n+\frac{\ell^2-\ell}{2}}, \ell)
    \simeq \Gr_{\hilb{S}{n+\frac{\ell^2+\ell}{2}}}(\cal E_{o, n+\frac{\ell^2+\ell}{2}}^\vee[1], \ell).
\end{equation}
Both derived Grassmannians are smooth of the expected dimension $2n$. 
The classical Quot scheme description of these moduli spaces
was also studied by Koseki
\cite[Theorem~4.1 and Corollary~4.3]{koseki26},
who established their smoothness and expected dimensions. In particular, their
derived structures are trivial and their virtual fundamental classes coincide with their ordinary fundamental classes.

Two projections 
\[
\begin{gathered}
    p_+ : M^\ell(n) \to \hilb{S}{n+\frac{\ell^2-\ell}{2}},\\
    p_- : M^\ell(n) \to \hilb{S}{n+\frac{\ell^2+\ell}{2}}
\end{gathered}
\]
are given by 
\[
p_+(\cal E) = \pi_*(\cal E((1-\ell)C)),\qquad p_-(\cal E) = \pi_*(\cal E(-\ell C)).
\]
We record the global form of the incidence construction of
Nakajima and Yoshioka.  In the following arguments we may omit $\mathrm{id}$ when there is no confusion.

\begin{lemma}\label[lemma]{lem:global_incidence}
Let $\ell\geq 0$, $M=M^\ell(n)$ and $N=n+\binom{\ell}{2}$. Let $\mathcal W$ be the
universal rank-$\ell$ quotient bundle for the Grassmannian projection
$p_+\colon M\to S^{[N]}$. On $M\times S$ there is a canonical short
exact sequence
\begin{equation}\label{seq:NY_exact_seq}
 0\longrightarrow (p_-\times\mathrm{id}_S)^*\mathcal U_{N+\ell}
 \longrightarrow (p_+\times\mathrm{id}_S)^*\mathcal U_N
 \longrightarrow \mathcal W\boxtimes\mathcal O_o
 \longrightarrow 0.
\end{equation}
\end{lemma}
\begin{proof}
    For $\ell=0$, both projections are the identity and $\mathcal W=0$.

    Assume $\ell\geq 1$. Set $\mathcal J=(p_+\times\mathrm{id}_S)^*\mathcal U_N$ and let $j_o\colon M\hookrightarrow M\times S$ be the section at $o$.
    By the universal property of the derived Grassmannian,
    we have a surjection
    \[
        \mathcal H^0(\bb Lp_+^*\cal E_{o,N})
        \twoheadrightarrow \cal W.
    \]
    Since
    \[
        \mathcal H^0(\bb Lp_+^*\cal E_{o,N})
        \simeq (i_o\circ p_+)^*\cal U_N
        = j_o^*\cal J,
    \]
    we obtain a surjection
    $j_o^*\cal J\twoheadrightarrow\cal W$.
    Since $j_o$ is a closed immersion, we obtain a surjection
    \[
    \mathcal J\twoheadrightarrow (j_o)_*j_o^*\mathcal J
    \twoheadrightarrow (j_o)_*\mathcal W
    =\mathcal W\boxtimes\mathcal O_o.
    \]
    Let $\cal K\subseteq\cal J$ be the kernel of this surjection. This is an ideal sheaf, thus there is a short exact sequence
    \[
    0\longrightarrow \mathcal W\boxtimes\mathcal O_o
    \longrightarrow \cal O_{M\times S}/\cal K
    \longrightarrow \cal O_{M\times S}/\cal J
    \longrightarrow 0.
    \]
    Then $\cal O_{M\times S}/\cal K$ is flat over $M$ with fibers of length $N+\ell$ since the outer two terms are flat over $M$ with lengths of fiber being $\ell$ and $N$ respectively. By the universality of Hilbert schemes, there exists a unique morphism $f:M\to \hilb{S}{N+\ell}$ such that
    \[
    \cal K = (f\times \id_S)^*\cal{U}_{N+\ell}.
    \]

    For each closed point $t\in M$, write $p_+(t)=[Z]$ and set
    \[
        \cal J_t := \cal J|_{\{t\}\times S},\qquad
        \cal K_t := \cal K|_{\{t\}\times S},\qquad
        \cal W_t := \cal W|_{\{t\}}.
    \]
    By the definition of the universal ideal sheaf, $\cal J_t \simeq \cal I_Z$.
    Since $\cal W\boxtimes\cal O_o$ is flat over $M$, restriction to the fiber over $t$ yields
    \[
        0\longrightarrow \cal K_t
        \longrightarrow \cal I_Z
        \longrightarrow \cal W_t\otimes_{\CC}\cal O_o
        \longrightarrow 0.
    \]
    By the universality of derived Grassmannian, a closed point $t\in M$ is corresponded to $\cal J_t$ and a surjection $\cal J_t|_{o}\twoheadrightarrow\cal W_t$. Thus $f(t) = [\cal K_t]$, where the bracket means the ideal sheaf is seen as a point of the Hilbert scheme. On the other hand, by the incidence description following Remark~4.2 in
    \cite{nakajimaPerverseCoherentSheaves2010}, we have
    \[
        p_-(t)
        = [\ker(\cal J_t \to
        \cal W_t\otimes_{\CC}\cal O_o)]
        = [\cal K_t].
    \]
    Hence $f = p_-$ on every closed point of $M$. Since $M$ is reduced and $\hilb{S}{N+\ell}$ is separated, $f = p_-$ on M. Therefore, 
    \[
    \cal K = (p_-\times \id_S)^*\cal{U}_{N+\ell}.
    \]
\end{proof}
Retain the notation of Lemma~\ref{lem:global_incidence} and set
$\mathcal J=(p_+\times\mathrm{id}_S)^*\mathcal U_N$.
We also write $\pi$ and $i$ for their products with $\mathrm{id}_M$. The following lemma describes the universal sheaf on $M\times \hat{S}$. It is a global version of a short exact sequence in the construction of Nakajima and Yoshioka\cite{nakajimaPerverseCoherentSheaves2010}.

\begin{lemma}\label[lemma]{lem:universal_blowup}
There exists a universal sheaf $\mathcal I_\ell$ on $M\times\widehat S$
with $\det\mathcal I_\ell\simeq\mathcal O_{M\times\widehat S}$
and a short exact sequence
\begin{equation}\label{seq:universal_blowup}
 0\longrightarrow\mathcal I_\ell(-\ell C)
 \longrightarrow\pi^*\mathcal J
 \xrightarrow{\ \varphi\ }i_*(\mathcal W\boxtimes\mathcal O_C)
 \longrightarrow 0.
\end{equation}
Moreover, $\mathbb L\pi^*\mathcal J\simeq\pi^*\mathcal J$.
\end{lemma}
\begin{proof}
    Since $\pi^{-1}(o)=C$ scheme-theoretically, pulling back the surjection
    in \eqref{seq:NY_exact_seq} gives
    \[
    \varphi\colon\pi^*\mathcal J\twoheadrightarrow
    i_*(\mathcal W\boxtimes\mathcal O_C).
    \]
    Set $\mathcal F=\ker\varphi$ and $\mathcal I_\ell=\mathcal F(\ell C)$. Fix a closed point $t\in M$ and let $\mathcal E$ be
an $\ell$-stable sheaf representing $t$.
We use a subscript $t$ to denote restriction to
the fiber over $t$.
Since the target of $\varphi$ is flat over $M$,
restriction to this fiber gives an exact sequence
\[
    0\longrightarrow\mathcal F_t
    \longrightarrow\pi^*\mathcal J_t
    \xrightarrow{\varphi_t}
    \mathcal W_t\otimes_{\mathbb C}i_*\mathcal O_C
    \longrightarrow 0.
\]
Under the Grassmannian description, $t$ corresponds
to the quotient
$\mathcal J_t|_o\twoheadrightarrow\mathcal W_t$.
Dualizing it gives the subspace
\[
    U=\mathcal W_t^\vee
    \subseteq\operatorname{Hom}_S(\mathcal J_t,\mathcal O_o).
\]
By the construction in the proof of
\cite[Theorem~4.1]{nakajimaPerverseCoherentSheaves2010},
\[
    \mathcal E(-\ell C)\simeq
    \ker\bigl(\pi^*\mathcal J_t
    \xrightarrow{\mathrm{ev}_U}
    U^\vee\otimes_{\mathbb C}i_*\mathcal O_C\bigr).
\]
Under the identification $U^\vee\simeq\mathcal W_t$,
the evaluation map $\mathrm{ev}_U$ coincides with
$\varphi_t$, since both are obtained by pulling back
the map
$\mathcal J_t\to\mathcal W_t\otimes_{\mathbb C}\mathcal O_o$
induced by the quotient above.
Comparing kernels gives
$\mathcal F_t\simeq\mathcal E(-\ell C)$ and hence
\[
    \mathcal I_{\ell,t}=\mathcal F_t(\ell C)
    \simeq\mathcal E.
\]
    
    In particular, $\mathcal I_{\ell,t}$ has rank one, trivial determinant and second Chern class $n$. For a very ample divisor $H$ on $\widehat S$,
    Riemann--Roch gives
    \[
    \chi(\widehat S,\mathcal I_{\ell,t}(dH))
    =\chi(\widehat S,\mathcal O_{\widehat S}(dH))-n.
    \]
    The flattening stratum for this Hilbert polynomial contains every closed point of $M$, hence equals $M$ since $M$ is reduced and of finite type over $\CC$. Thus $\mathcal I_\ell$ is flat over $M$.
    Its classifying morphism $M\to M$ fixes every closed point since $\cal I_{\ell,t}$ represents $t$ and is therefore the identity, as $M$ is reduced and separated.
    This proves that $\mathcal I_\ell$ is a universal sheaf.

    Now we verify that the global determinant of $\cal I_\ell$ is trivial. 
    
    Since $\pi$ is the blowup along a smooth center of codimension two, it has Tor-dimension at most one. As $\cal J$ is an ideal sheaf, derived pullback of the short exact sequence 
    \[
        0\longrightarrow\cal J
        \longrightarrow \cal O
        \longrightarrow \cal O/\cal J
        \longrightarrow 0.
    \]
    implies for any $j\geq1$
    \[
    \bb L_j\pi^*\cal J \simeq \bb L_{j+1}\pi^*(\cal O/\cal J)=0.
    \]
    Thus 
    $
    \bb L\pi^*\cal J \simeq \pi^*\cal J.
    $
    Consequently, $\det(\pi^*\mathcal J)\simeq\pi^*\det\mathcal J\simeq\mathcal O$.

    For $i_*(\mathcal W\boxtimes\mathcal O_C)$, tensoring the standard resolution of $\mathcal O_C$ with $\mathcal W$ via the external tensor product gives
    \[
        0\to\mathcal W\boxtimes\mathcal O_{\hat S}(-C)
        \to\mathcal W\boxtimes\mathcal O_{\hat S}
        \to i_*(\mathcal W\boxtimes\mathcal O_C)\to0.
    \]
    Taking determinants yields
    \[
        \det i_*(\mathcal W\boxtimes\mathcal O_C)
        \simeq\mathcal O(\ell C).
    \]
    Therefore,
    \[
    \begin{aligned}
    \det\mathcal I_\ell
    &=\det(\mathcal F(\ell C))\\
    &\simeq\det\mathcal F
    \otimes\mathcal O(\ell C)^{\otimes\operatorname{rk}\mathcal F}\\
    &\simeq\mathcal O(-\ell C)\otimes\mathcal O(\ell C)\\
    &\simeq\mathcal O_{M\times\widehat S}.
    \end{aligned}
    \]
\end{proof}
Let $q:M^\ell(n) \times \hat{S} \to M^\ell(n)$ be the projection and $\cal I_\ell\in Coh(M^\ell(n) \times \hat{S})$ be the universal sheaf as in \cref{lem:universal_blowup}, we define 
\[
\cal T_\ell = \bb Rq_*([\cal O] - [\cal I_\ell])\in K^0(M^\ell(n)).
\]
We use the following diagram to compute $\cal T_\ell$:
\[
\begin{tikzcd}[row sep=large, column sep=small]
& & M^\ell(n)
    \arrow[dd,"p_+"{pos=0.3}]
& \\
M^\ell(n)\times C
    \arrow[r,hook,"\mathrm{id}\times i"]
&
M^\ell(n)\times\hat S
    \arrow[ur,"q"]
    \arrow[rr,"\mathrm{id}\times\pi"{pos=0.3},crossing over]
    \arrow[dd,"p_+\times\mathrm{id}"']
& &
M^\ell(n)\times S
    \arrow[ul,"p_S"']
    \arrow[dd,"p_+\times\mathrm{id}"]
\\
& &
S^{[n+\frac{\ell^2-\ell}{2}]}
    \arrow[dr,hook,"i_o"]
&
\\
&
S^{[n+\frac{\ell^2-\ell}{2}]}\times\hat S
    \arrow[rr,"\mathrm{id}\times\pi"]
& &
S^{[n+\frac{\ell^2-\ell}{2}]}\times S
\end{tikzcd}
\]
For fixed $n$ and $\ell\gg 0$, we have
$M^\ell(n)\simeq\hilb{\hat S}{n}$.
Under this identification, $\mathcal I_\ell$
and the universal ideal sheaf of $\hilb{\hat S}{n}\times \hat S$ differ by tensoring
with a line bundle pulled back from $\hilb{\hat S}{n}$.
Since both have rank one and trivial determinant,
they are isomorphic.
Consequently,
\[
    \mathcal T_\ell=\mathcal O_{\hat S}^{[n]}
    \quad\text{in }K^0(\hilb{\hat S}{n}).
\]
 We have the following conclusion.
\begin{proposition}\label{prop:assympototic_tautological_sheaf}
    Let $N = n+\frac{\ell^2-\ell}{2}$ and $\cal W$ be rank $\ell$ universal quotient bundle on $\Gr_{\hilb{S}{N}}(\cal E_{o,N}, \ell)$. As $K$-theoretic classes, we have
    \[
    \cal T_\ell = p_+^*O_S^{[N]} + \frac{\ell(\ell-1)}{2}p_+^*\cal E_{o,N} - (\ell-1)\cal W. 
    \]
\end{proposition}
\begin{proof}
    Let $\cal J = (p_+\times\id)^*\cal U_N$.
    By the construction in the proof of \cite[Theorem 4.1]{nakajimaPerverseCoherentSheaves2010}, we have a short exact sequence:
    \[
    0\to\cal{I}_\ell(-\ell C)\to \pi^*\cal{J}\to i_*(\cal{W}\boxtimes \cal{O}_C)\to 0.
    \]
    By tensoring $\cal O_{\hat{S}}(\ell C)$, we have
    \[
    [\cal I_\ell] = [\pi^*\cal J(\ell C)] - [i_*(\cal{W}\boxtimes \cal{O}_C(-\ell))],
    \]
    so
    \[
    [\cal T_\ell] = [\bb{R}q_*\cal{O}] - [\bb{R}q_*(\pi^*\cal J(\ell C))] + [\bb{R}q_*(i_*(\cal{W}\boxtimes \cal{O}_C(-\ell)))].
    \]
    By using projection formula, flat base change and Riemann-Roch for $\bb P^1$, we get
    \[
    \begin{gathered}
    [\bb{R}q_*(i_*(\cal{W}\boxtimes \cal{O}_C(-\ell)))]
    =
    [\cal W\otimes_{\bb C}\bb R\Gamma(C,\cal O_C(-\ell))]
    \\
    =
    \chi(C,\cal O_C(-\ell))[\cal W]
    = 
    (1-\ell)[\cal W].
    \end{gathered}
    \]
    Consider the exact sequence
    \[
    0\to \cal{O}_{\hat S}((j-1)C)\to \cal{O}_{\hat S}(jC)\to i_*\cal {O}_C(-j)\to 0.
    \]
    It implies 
    \[
    \begin{aligned}
        [\bb R\pi_*\cal{O}(jC)] 
        &= [\bb R\pi_*\cal{O}((j-1)C)] + [\bb R\pi_*i_*\cal{O}_C(-j)]\\
        &= [\bb R\pi_*\cal{O}((j-1)C)] + \chi(C,\cal{O}_C(-j))[\cal O_o]\\
        &= [\bb R\pi_*\cal{O}((j-1)C)] + (1-j)[\cal O_o]\\
    \end{aligned}
    \]
    Summing from $j=1$ to $j=\ell$, we get
    \[
    \begin{aligned}
    [\bb R\pi_*\cal{O}(\ell C)] &= [\bb R\pi_*\cal{O}] - \frac12 \ell(\ell-1)[\cal O_o]\\
    &= [\cal O_S] - \frac12 \ell(\ell-1)[\cal O_o]
    \end{aligned}
    \]
    By \cref{lem:universal_blowup} we have $\bb L\pi^*\cal J = \pi^*\cal J$. By projection formula and functoriality of derived pullback pushforward, there is
    \[
    \begin{aligned}
        [\bb Rq_*(\bb L\pi^*\cal{J}(\ell C))] 
        &= [\bb R(p_S)_*(\cal J \otimes^{\bb L} \bb R\pi_*\cal O_{\hat S}(\ell C))]\\
        &= [\bb R(p_S)_*\cal J] - \frac12 \ell(\ell-1)[\bb R(p_S)_*(\cal J \otimes^{\bb L} \cal O_o)]\\
        &= [\bb R(p_S)_*\cal J] - \frac12 \ell(\ell-1)p_+^*[\cal E_{o,N}]
    \end{aligned}
    \]
    Combine all these identities, we have
    \[
    \begin{aligned}
        [\cal T_\ell] 
        &= [\bb{R}(p_S)_*(\cal O_S - \cal J)] + \frac12 \ell(\ell-1)p_+^*[\cal E_{o,N}] - (\ell-1)[\cal W]\\
        &= [p_+^*\cal O_S^{[N]}] + \frac12 \ell(\ell-1)p_+^*[\cal E_{o,N}] - (\ell-1)[\cal W].
    \end{aligned}
    \]
\end{proof}
\section{The G\"ottsche-Mellit Character}
\label{sec:gm_char}
Let $\{c_i;i\geq2\}$ be formal variables with the grading $\deg c_i = i$. For $F\in\mathscr{C} = \bb Q[c_2,c_3,\ldots]$, we write 
\[
F(\cal E_{o,n}) := F(c_2(\mathcal E_{o,n}),c_3(\mathcal E_{o,n}),\ldots).
\]
Since $\cal E_{o,N}$ is the pullback of the universal sheaf, we have $c_1(\cal E_{o,N})=0$. Thus we omit $c_1$ in $\mathscr{C}$. 
Define the linear map $\chi_k:\mathscr{C}\to \QQ[[x]]$ to be
\[
\chi_k(F) = \frac{1}{Z_{S,k}}\sum_{n\geq0}x^n\int_{\hilb{S}{n}}c(\cal O_S^{[n]})^k F(\cal E_{o,n}),
\]
where $x$ is a formal variable.
We will show that this map is multiplicative, thus we call it the G\"ottsche-Mellit character(GM character for short) to emphasize its role played in the proof of their conjecture.

We define another family of formal variables $\{h_j;j\geq 0\}$ by
\[
\sum_{j\geq0} h_ju^j := 
\left(1+\sum_{i\geq2}(-1)^ic_iu^i\right)^{-1}.
\]
In short hand, we write 
\[
h_u = (c_{-u})^{-1}
\]
We have the following relation for $\chi_k$:
\begin{proposition}\label{prop:char_recursion}
    For $k\geq0$, every $j\geq0$ and $F\in\mathscr{C}$, 
    \begin{equation}\label{eq:char_recursion}
    \chi_k ((-1)^jc_{j+2}F) = x\chi_k
    \left(
        F\sum_{i=0}^k\binom{k}{i}h_{i+j}.
    \right)
    \end{equation}
\end{proposition}
\begin{proof}
    Taking $\ell = 1$ in \cref{eq:perverse_grass_isomorphism}, we have
    \[
    M^1(n) \simeq \bb{P}_{\hilb{S}{n}}(\cal E_{o,n}) \simeq \bb{P}_{\hilb{S}{n+1}}(\cal E_{o,n+1}^\vee[1]).
    \]
    Let $\cal W$ be the universal quotient bundle. In this case, $\rk \cal W=1$.
    By \cref{lem:global_incidence},
    we have a short exact sequence
    \begin{equation}
        0 \to (p_-\times\id)^*\cal U_{n+1}
        \to (p_+\times\id)^*\cal U_n
        \to \cal W\boxtimes\cal O_o
        \to 0.
    \end{equation}
    By K-theoretical restriction to $M^1(n)\times\{o\}$, we have 
    \[
    p_+^*[\cal E_{o,n}] - p_-^*[\cal E_{o,n+1}] 
    = [\cal W]\sum_{d=0}^2(-1)^d[\textstyle\bigwedge^d T_o^*S]
    = 0,
    \]
    hence $p_+^*F(\cal E_{o,n}) = p_-^*F(\cal E_{o,n+1})$.

    Let $v$ be the Chern root of $\cal W$. By taking quotient and pushforward along $p_S$ in \cref{seq:NY_exact_seq} we get 
    \[
    0 \to \cal W \to p_-^*\cal{O}_{S}^{[n+1]} \to p_+^* \cal{O}_S^{[n]} \to 0.
    \]
    Thus 
    \[
    \begin{gathered}
    p_-^*[\cal{O}_{S}^{[n+1]}] = p_+^* [\cal{O}_S^{[n]}] + [\cal W]\\
    \Longrightarrow p_-^*c(\cal{O}_{S}^{[n+1]})^k = p_+^* c(\cal{O}_S^{[n]})^k c(\cal W)^k = p_+^* c(\cal{O}_S^{[n]})^k (1+v)^k.\\
    \end{gathered}
    \]
    Consider the integral on $M^1(n)$:
    \[
    \begin{aligned}
    I_{n,j}(F)
    &= 
    \int_{M^1(n)} p_-^*
    \left(
        c(\cal O_S^{[n+1]})^k F(\cal E_{o,n+1})
    \right)v^j
    \\
    &=
    \int_{M^1(n)} p_+^*
    \left(
        c(\cal O_S^{[n]})^k F(\cal E_{o,n})
    \right)v^j(1+v)^k.
    \end{aligned}
    \]
    Applying the pushforward formula of derived Grassmannian \cref{prop:gysin-schur} on $p_+$ with $d=1, r=1, \lambda = (j)$, we have $p_{+*}v^j = h_j(\cal E_{o,n})$. Thus
    \[
    I_{n,j}(F) = \int_{\hilb{S}{n}} c(\cal O_S^{[n]})^k F(\cal E_{o,n}) \sum_{i=0}^k \binom{k}{i}h_{i+j}(\cal E_{o,n}).
    \]
    Likewise, applying \cref{prop:gysin-schur} on $p_-$ with $c_1(\cal W^\vee)$ and virtual rank of $\cal E^\vee[1]$ is $-1$, we have $(p_-)_*(-v)^j = h_{j+2}(\cal E^\vee[1])$. Since $[\cal E^\vee[1]] = -[\cal E^\vee]$ in $K$-theory, there is
    \begin{gather}
        h_u(\cal E^\vee[1]) = c_{-u}(\cal E^\vee[1])^{-1} = c_{-u}(\cal E^\vee) = c_u(\cal E).
    \end{gather}
    Thus 
    \[
    (p_-)_*v^j = (-1)^jc_{j+2}(\cal E_{o,n+1}),
    \]
    which implies
    \[
    I_{n,j}(F) = \int_{\hilb{S}{n+1}} c(\cal O_S^{[n+1]})^k F(\cal E_{o,n+1}) (-1)^jc_{j+2}(\cal E_{o,n+1}).
    \]
    Multiplying $x^{n+1}$ and taking sum on both sides, we have
    \begin{gather*}
    \sum_{n\geq0} x^n\int_{\hilb{S}{n}} c(\cal O_S^{[n]})^k F(\cal E_{o,n}) (-1)^jc_{j+2}(\cal E_{o,n})\\
    =
    x\sum_{n\geq0} x^n\int_{\hilb{S}{n}} c(\cal O_S^{[n]})^k F(\cal E_{o,n}) \sum_{i=0}^k \binom{k}{i}h_{i+j}(\cal E_{o,n}).
    \end{gather*}
    Divided by $Z_{S,k}$, there is
    \[\chi_k\left((-1)^jc_{j+2}F\right) = x\chi_k\left(F\sum_{i=0}^k \binom{k}{i}h_{i+j}\right).\]
\end{proof}
Now suppose there is a $\QQ$-linear map $\delta$ satisfying $\delta(1) = 0$ and \cref{eq:char_recursion}. 
\\
Set 
\[
\mathfrak{b} = \left(\delta(F);F\in\mathscr{C}\right)\subseteq\QQ[[x]], \qquad\mathfrak{m} = (c_2,c_3,\ldots)\subseteq\mathscr{C}.
\]
By the structure of polynomial ring, we have the direct sum decomposition 
\[ \mathscr{C} = \QQ\oplus \mathfrak{m}.\] Together with $\delta(1) = 0$, we have 
\(\delta(\mathscr{C}) = \delta(\mathfrak{m}).\)

By the recursion relation \cref{eq:char_recursion}, for $F\in\mathfrak{m}$ there is
\(
\delta(F) \in x\mathfrak{b},
\)
which implies $\delta(\mathfrak{m})\subseteq x\mathfrak{b}$. Thus $\mathfrak{b}\subseteq x\mathfrak{b}$. 
Since $\QQ[[x]]$ is a Noetherian local ring, $(x)$ is the maximal ideal. By Nakayama's lemma, 
\[
\delta(\mathscr{C}) = 0.
\]
For a fixed polynomial $G\in\mathscr{C}$, define $\delta_G(F) = \chi_k(FG) - \chi_k(F)\chi_k(G)$. We can verify that $\delta_G$ satisfies \cref{eq:char_recursion} for any $G\in\mathscr{C}$ and $\delta_G(1) = 0$. Therefore, we have the following:
\begin{proposition}
    $\chi_k$ is multiplicative.
\end{proposition}

These properties of $\chi_k$ are preserved under completion. In fact, 
let $\mathscr C_d$ be the degree $d$ part of $\mathscr C$, then $\mathscr C = \bigoplus_{d\geq0} \mathscr C_d$. The graded completion of $\mathscr C$ is 
\[
\widehat{\mathscr C} = \prod_{d\geq 0}\mathscr C_d.
\]
For $F\in  \mathscr C_d$, $F(\cal E_{o, N})\in H^{2d}(S^{[N]},\mathbb Q)$. Since $\dim \hilb{S}{N} = 2N$,  we have $F(\cal E_{o, N})=0$ for $d>2N$, and hence
\[
\chi_k(\mathscr C_d)\subseteq x^{\lceil d/2\rceil} \QQ[[x]].
\]
Thus $\chi_k$ can be extended uniquely to a continuous algebra homomorphism 
\[
\widehat{\chi_k} :\widehat{\mathscr C} \to \QQ[[x]]
\]
with respect to the degree filtration on $\mathscr C$ and $x$-adic topology. By abuse of notation, we still denote this extension by $\chi_k$.

\section{Symplectic character and Blow-up Formula}
\label{sec:proof}

We prove \cref{thm:blowup} in this section. 
\subsection{Symplectic character identities}
Following \cite[Section~5]{bumpAveragesCharacteristicPolynomials2006},
we denote by $\usp$ the compact symplectic
group of rank $\ell$ in its defining representation on
$\CC^{2\ell}$, equipped with the normalized Haar measure $dU$. The maximal torus $\bb T_\ell$ is
    \[
    \{\diag(q_1, q_1^{-1}, \ldots, q_\ell, q_\ell^{-1});|q_i| = 1\}.
    \]
    Weyl group is 
    \[
    W(\bb T_\ell) \cong (\bb Z/2\bb Z)^\ell\rtimes\mathfrak S_\ell.
    \]
We introduce some conclusions related to symplectic representation to be used later.
\begin{proposition}[Weyl integration formula,\cite{bumpAveragesCharacteristicPolynomials2006}]\label{prop:Weyl_integral}
    Let $F$ be a continuous class function on $\usp$ whose restriction to the maximal torus is a Laurent polynomial in $q_1,\ldots,q_\ell$. By abuse of notation, we denote this restriction also by $F(\mathbf q)$.
    We have the following 
    \[
    \int_{\usp} F(U)dU = \frac{1}{2^\ell\ell!}\ct_{\mf{q}}
    \left(
        F(\mf q)\Delta_\ell(\mf q)
    \right),
    \]
     where
    \[
    \Delta_\ell(\mf q) = \prod_{i=1}^\ell (1-q_i^2)(1-q_i^{-2})
    \prod_{1\leq i<j\leq\ell} (q_i + q_i^{-1} - q_j - q_j^{-1})^2,
    \]
    $\ct_{\mf q}$ denotes the constant term with respect to $q_1,\ldots,q_\ell$.
\end{proposition}
Throughout this section, we identify Laurent polynomials in $q_1,\ldots,q_\ell$ with functions on $\bb T_\ell$ by regarding the $q_i$ as the coordinate characters of $\bb T_\ell$.
In computations regarding constant terms, the $q_i$ are treated as formal variables.
\begin{proposition}[\cite{bumpAveragesCharacteristicPolynomials2006}]\label{prop:symplectic_char}
    For $L>0$, let $a_1,\ldots,a_L$ be formal variables and $\nu$ be a partition of integers. Then we have
    \[
    \int_{\usp} \prod_{i=1}^L\det(I+a_iU) dU = \sum_{\nu_1\leq\ell} s_{2\nu}(a_1,\ldots,a_L),
    \]
    where 
    \[
    2\nu = (2\nu_1, 2\nu_2, \ldots).
    \]
\end{proposition}

\begin{proposition}[Littlewood identity, \cite{macdonaldSymmetricFunctionsHall2023}]\label{prop:littlewood_identity}
\[
\sum_{\nu} s_{2\nu}(a_1,\ldots, a_L) 
= \prod_{1\leq i \leq j \leq L}(1-a_ia_j)^{-1}.
\]
\end{proposition}

\cref{prop:symplectic_char} and \cref{prop:littlewood_identity} together imply the following lemma:
\begin{lemma}\label{lem:dual_cauchy}
Set $\mathfrak{a} = (a_1,\ldots,a_L)\subseteq \bb{Q}[[a_1,\ldots, a_L]]$, then
\[
\int_{\usp} \prod_{i=1}^L\det(I+a_iU) dU
\equiv
\prod_{1\leq i \leq j \leq L}(1-a_ia_j)^{-1}
\pmod{\mathfrak{a}^{2\ell+2}}
\]
\end{lemma}
\subsection{From derived Grassmannians to Weyl integrals}
Recall the $\cal T_\ell$ discussed in \cref{sec:wall-crossing}. Define the generating series
\[
Q_{\ell,k} := \frac{1}{Z_{S,k}} \sum_{n\geq0}x^n\int_{M^\ell(n)} c(\cal T_\ell)^k,\qquad\text{for }\ell\geq 2.
\]
For fixed $k$, we have
\[
\lim_{\ell\to\infty} Q_{\ell,k} = \frac{Z_{\hat S,k}}{Z_{S,k}}.
\]
By \cref{prop:assympototic_tautological_sheaf},
\[
\cal T_\ell = p_+^*\cal O_S^{[N]} + \frac{\ell(\ell-1)}{2}p_+^*\cal E_{o,N} - (\ell-1)\cal W.
\]
where $N = n + \ell(\ell-1)/2$.
\begin{gather*}
Q_{\ell,k} = \frac{x^{-\ell(\ell-1)/2}}{Z_{S,k}}\cdot
\\
\sum_{N\geq \ell(\ell-1)/2}
x^N
\int_{\Gr_{\hilb{S}{N}}(\cal E_{o,N}, \ell)}
p_+^*c(\cal O_S^{[N]})^kp_+^*c(\cal E_{o,N})^{k\ell(\ell-1)/2}
c(\cal W)^{-k(\ell-1)}
\\
= \frac{x^{-\ell(\ell-1)/2}}{Z_{S,k}}
\sum_{N\geq \ell(\ell-1)/2}
x^N
\int_{\hilb{S}{N}}
c(\cal O_S^{[N]})^k 
c(\cal E_{o,N})^{k\ell(\ell-1)/2}
p_{+*}
\left(
    c(\cal W)^{-k(\ell-1)}.
\right)
\end{gather*}
Applying pushforward formula \cref{prop:gysin-residue} on $p_{+*}$:
\begin{align*}
p_{+*}
\left(
    c(\cal W)^{-k(\ell-1)}
\right)
&= \frac{1}{\ell!} \res_{\mf v}\prod_{1\leq i\neq j\leq \ell}(v_i-v_j)
\prod_{i=1}^\ell \frac{h_{1/v_i}(\cal{E}_{o,N})}{v_i(1+v_i)^{k(\ell-1)}}d\mf v.
\end{align*}
Let 
\[
C(z) = 1 + \sum_{j\geq 2}c_j z^j,\qquad H(v) = \sum_{j\geq 0}\chi_k(h_j)v^{-j-1},
\]
then we have
\[
\begin{aligned}
Q_{\ell,k}
={}&\frac{x^{-\ell(\ell-1)/2}}{\ell!}
\res_{\mathbf v}
\prod_{i\ne j}(v_i-v_j)\\
&\cdot
\frac{
\chi_k\left(
C(1)^{k\ell(\ell-1)/2}\prod_{i=1}^{\ell}h_{1/v_i}
\right)}
{\prod_{i=1}^{\ell}v_i(1+v_i)^{k(\ell-1)}}d\mf v.
\end{aligned}
\]
The multiplicativity of $\chi_k$ implies
\begin{gather}
Q_{\ell,k} = \frac{x^{-\ell(\ell-1)/2}\chi_k(C(1))^{k\ell(\ell-1)/2}}{\ell!}\cdot
\notag
\\
\qquad\qquad
\res_{\mf v}\prod_{i\neq j}(v_i-v_j)\prod_{i=1}^\ell 
\frac{H(v_i)}{(1+v_i)^{k(\ell-1)}}d\mf v.\label{eq:intermediate_res}
\end{gather}
Let 
\[
Y(v) = H(v)^{-1}.
\]
By multiplicativity of $\chi_k$
\[
Y(v) = v\chi_{k}(C(-v^{-1})) = v + \sum_{j\geq2}(-1)^j\chi_k(c_j)v^{1-j}.
\]
By \cref{eq:char_recursion}
\begin{equation}\label{eq:spectral_equation}
Y(v) = v + x\left[(1+v)^kH(v)\right]_{v<0} = v + x\left[\frac{(1+v)^k}{Y(v)}\right]_{v<0}.
\end{equation}
Here $[-]_{v<0}$ denotes the negative degree part of corresonding Laurent series in the variable $v$.
\begin{remark}
Equation \cref{eq:spectral_equation} is equivalent to the polynomiality condition
\[
    Y(v)-x\frac{(1+v)^k}{Y(v)}
    \in \mathbb{Q}[[x]][v].
\]
This condition can be viewed as the nonequivariant limit of a higher-time deformation of the fundamental $A_1$-type $qq$-character identity \cite{Nekrasov}, with
$\tau(z)=(k-2)\log(1+z)$ in the notation of \cite{GrekovNekrasov}.
\end{remark}

Now we give a concrete construction of the solution to the above function equation \cref{eq:spectral_equation}. 

Define a new formal variable $y$ by the relation $x = -y(1-(m+1)y)^m$. Denote $\beta = (1-(m+1)y)^{-1}$.
\begin{proposition}\label{eq:spectral_solution}
    Let $s$ be a parameter and 
    \begin{gather*}
        v(s) = \beta\left(\frac1s + ky + ys\right),\\
        \widetilde{Y}(s) = \beta s^{-1}(1+ys)^k.
    \end{gather*}
    Then $v(s)$ and $\widetilde{Y}(s)$ satisfy the equation \cref{eq:spectral_equation}.
\end{proposition}
\begin{proof}
Define the involution 
\[\iota(s) = \frac{1}{ys}.\] Immediately, we have two identities:
\[
1 + v(s) = \beta s^{-1}(1+s)(1+ys),\qquad v(\iota(s)) = v(s).
\]
Then
\[
\begin{aligned}
\widetilde Y(s)\widetilde Y(\iota(s))
&=\beta^2ys^{-k}(1+s)^k(1+ys)^k\\
&=y\beta^{2-k}(1+v(s))^k\\
&=-x(1+v(s))^k.
\end{aligned}
\]
Thus
\[
\widetilde Y(s) - \frac{x(1+v(s))^k}{\widetilde Y(s)}
 = \widetilde Y(s) + \widetilde Y(\iota(s)).
\]
Let $\bb K = \bb Q(y)$. By definition, $s$ satisfies the quadratic equation
\[
s^2 + \left(k-\frac{1}{y\beta}v\right)s + y^{-1} = 0.
\]
This implies that as a fields extension, \[[\bb K(s):\bb K(v)]\leq 2.\] On the other hand, $\iota$ induces a nontrivial $\bb K(v)$-automorphsim on $\bb K(s)$. Thus $\bb K(s)$ is a quadratic field extension of $\bb K(v)$ whose Galois group is generated by $\iota$. Since $\widetilde Y(s) + \widetilde Y(\iota(s))$ is $\iota$-invariant, it is a rational function in $\bb K(v)$. Furthermore, possible poles of $\widetilde Y(s) + \widetilde Y(\iota(s))$ can only be $s = 0,\infty$, hence its only poles as a rational function in $v$ lies on $v=\infty$. Therefore, $\widetilde Y(s) + \widetilde Y(\iota(s))\in\bb K[v]$.

Since
\[
v^{-1} = \frac{s}{\beta(1 + kys + ys^2)}\in\bb{K}[[s]]
\]
and $\beta^{-1}\neq 0$, by formal inverse function theorem at $s=0$ we have the inverse formal series
\[
s(v) \in v^{-1}\bb{K}[[v^{-1}]].
\]
Meanwhile, comparing $\widetilde{Y}(s)$ and $v(s)$ gives us
\(
\widetilde{Y}(s) - v(s) = O(s),
\)
thus 
\[
\widetilde{Y}(s(v)) - v \in v^{-1}\bb{K}[[v^{-1}]].
\]
This implies
\[
\left[\widetilde Y(s(v))\right]_{v<0} = \widetilde{Y}(s(v)) - v.
\]
The conclusion $\widetilde Y(s) + \widetilde Y(\iota(s))\in\bb K[v]$ tells us 
\[
\begin{gathered}
\left[\widetilde Y(s(v)) - \frac{x(1+v)^k}{\widetilde Y(s(v))}\right]_{v<0} = 0,
\\
\iff \left[\widetilde Y(s(v))\right]_{v<0} = \left[\frac{x(1+v)^k}{\widetilde Y(s(v))}\right]_{v<0},
\\
\iff \widetilde{Y}(s(v)) = v + x\left[\frac{(1+v)^k}{\widetilde Y(s(v))}\right]_{v<0}.
\end{gathered}
\]
\end{proof}
Note that the equation $\widetilde{Y}(s) = \widetilde{Y}(\iota(s))$ is equivalent with \[s^{k-2}(1+ys)^k = y(1+s)^k,\] which is exactly the defining equation of $\rho_i$'s in \cref{thm:blowup}.

The factor $x$ on the right-hand side ensures that \cref{eq:spectral_equation} has a unique solution in $\QQ((v))[[x]]$ by $x$-adic induction. Thus we have $Y(v(s)) = \widetilde{Y}(s)$. We also have
\[
\begin{gathered}
H(v(s)) = \frac{1}{\widetilde{Y}(s)} = \frac{s}{\beta(1+ys)^k},\\
\chi_k(C(1)) = -Y(-1) = -Y(v(-1)) = \beta(1-y)^k.
\end{gathered}
\]

Recall that every element $U\in\usp$ is conjugate to an element in maximal torus $\bb T_\ell$ with diagonal entries $q_1,q_1^{-1}\ldots,q_\ell,q_\ell^{-1}$. Thus 
\begin{equation}
    \det(I+aU) = \prod_{i=1}^\ell (1+aq_i)(1+aq_i^{-1})\label{eq:diagonal_det},
\end{equation}
where $a$ can be treated as a formal variable. Then for $a_1,\ldots,a_L, L>0$,we have
\begin{equation}
\prod_{r=1}^L\det(I+a_rU) = \prod_{i=1}^\ell\prod_{r=1}^L(1+a_rq_i)(1+a_rq_i^{-1}).
\end{equation}
Applying \cref{prop:Weyl_integral} on $F(U) = \prod_{r=1}^L\det(I+a_rU)$, there is
\begin{gather}
\frac{1}{2^\ell\ell!}
\operatorname{CT}_{\mathbf q}
\left(
\Delta_\ell(\mathbf q)
\prod_{i=1}^\ell\prod_{r=1}^L
(1+a_rq_i)(1+a_rq_i^{-1})
\right)\notag
\\
=
\int_{\usp}
\prod_{r=1}^L\det(I+a_rU)\,dU.\label{eq:intermediate_goal}
\end{gather}
Our current goal is to obtain left hand side of \cref{eq:intermediate_goal} from the residue \cref{eq:intermediate_res}.

Let 
\begin{equation}\label{eq:w_substitution}
s = -\frac{1+w}{y+w},\qquad \tilde{\beta} = \beta(1-y)^2,\qquad T(w) = 1+y +w + \frac{y}{w}
\end{equation}
This choice of parametrization is compatible with the formal inverse branch we chosen in the proof of above theoem,
then a direct computation gives
\[
\begin{gathered}
    1 + v(w) = \frac{\tilde{\beta}}{T(w)}, \\
    H(v)dv = \frac{(1-y/w^2)(1+y/w)^m}{(1-y)^m T(w)}\frac{dw}{w}.
\end{gathered}
\]
Furthermore, the substitution preserves the residue by \cite[Theorem 4.7 and Corollary 5.4]{gorchinskiyContinuousHomomorphismsAlgebras2016a}. 

Let $T_i = T(w_i)$. Using $m=k-2$ and $ x = -y\beta^{-m}$, we have
\[
x^{-1}\chi_k(C(1))^k
\widetilde{\beta}^{\,2-2k}
=
\frac{\beta^{m+k+2-2k}
(1-y)^{k^2+4-4k}}{-y}
=
\frac{(1-y)^{m^2}}{-y}.
\]
By direct computations we obtain from \cref{eq:intermediate_res}
\begin{align}\label{eq:q_intermediate_w}
Q_{\ell,k}
&=\frac{(1-y)^{m^2\ell(\ell-1)/2-m\ell}}
{\ell!(-y)^{\ell(\ell-1)/2}}\notag
\\&\quad
\cdot\ct_{\mf w}
\left(
\prod_{i\ne j}(T_i-T_j)
\prod_{i=1}^{\ell}
T_i^{m(\ell-1)-1}
\left(1-\frac{y}{w_i^2}\right)
\left(1+\frac{y}{w_i}\right)^m
\right).
\end{align}
Since $m(\ell-1)-1 \geq 0$, what inside the $\ct_{\mf w}$ is a Laurent polynomial. So we can make the substitution
\[
w_i\mapsto \frac{\sqrt{y}}{q_i}.
\]
By making substitution in \cref{eq:w_substitution} and \cref{eq:q_intermediate_w}, we obtain
\begin{align}
    T_i &= 1 + y + \sqrt y(q_i + q_i^{-1}),\label{eq:q_intermediate_T}
    \\
    Q_{\ell,k} &=\frac{(1-y)^{m^2\ell(\ell-1)/2-m\ell}}
    {\ell!}\notag
    \\&\quad
    \cdot\ct_{\mf q}
    \left(
        \prod_{i<j} (q_i + q_i^{-1} - q_j - q_j^{-1})^2
    \right.\notag
    \\&\qquad\cdot
    \left.
        \prod_{i=1}^\ell T_i^{m(\ell-1)-1}(1-q_i^2)(1+\sqrt{y}q_i)^m
    \right).\label{eq:q_intermediate_q}
\end{align}
Define 
\[\Phi_m(T_i) = \frac{q_i(1+\sqrt yq_i)^m-q_i^{-1}(1+\sqrt yq_i^{-1})^m}{q_i-q_i^{-1}}.\]
Note that the expression in \cref{eq:q_intermediate_T} is equivalent to
\[
T_i = (1+\sqrt{y}q_i)(1+\sqrt{y}q_i^{-1}),\qquad T_i+1-y = (1+\sqrt{y}q_i)+(1+\sqrt{y}q_i^{-1}).
\] 
Then $1+\sqrt{y}q_i$ and $1+\sqrt{y}q_i^{-1}$ are roots to the equation 
\[
z^2 - (T_i+1-y)z + T_i=0.
\]
By the construction of $\Phi_m$, we have the recursion 
\[
\Phi_{m+2} = (T_i + 1 - y)\Phi_{m+1} - T_i\Phi_m.
\]
Together with the initial value $\Phi_0(T_i) = 1, \Phi_1(T_i) = T_i-y$, we know that $\Phi_m(T_i)$ is a monic polynomial in $T_i$ with coefficient in $\QQ[y]$.

In the product \cref{eq:q_intermediate_q} only the factor $(1-q_i^2)(1+\sqrt{y}q_i)^m$ is not symmetric under $q_i\leftrightarrow q_i^{-1}$. Meanwhile, the symmetrization of the factor 
\[
(1-q_i^2)(1+\sqrt{y}q_i)^m 
\leadsto
\frac12
\left(
    (1-q_i^2)(1+\sqrt{y}q_i)^m 
    +
    (1-q_i^{-2})(1+\sqrt{y}q_i^{-1})^m 
\right)
\]
doesn't change the constant term and we have
\[
\begin{gathered}
\frac12
\left(
    (1-q_i^2)(1+\sqrt{y}q_i)^m 
    +
    (1-q_i^{-2})(1+\sqrt{y}q_i^{-1})^m 
\right)\\
=
\frac12
(1-q_i^2)(1-q_i^{-2})\Phi_m(T_i).
\end{gathered}
\]
Applying the symmetrization on $i=1,\ldots,\ell$, we have
\begin{equation}\label{eq:q_final_q}
    Q_{\ell,k}
 = 
\frac{(1-y)^{m^2\ell(\ell-1)/2-m\ell}}
    {2^\ell \ell!}
    \ct_{\mf q}
    \left(
        \Delta_{\ell}(\mf q) \prod_{i=1}^\ell T_i^{m(\ell-1)-1}\Phi_m(T_i)
    \right).
\end{equation}
\subsection{Proof of the blow-up formula}
Recall the definition of $\sigma_i$ and $\rho_i$ in \cref{sec:GM_conjecture}. We will omit the subsription of the $T_i$ and $q_i$ when the subscription has no actual effects on the computation. We have the following factorization of $\Phi_m(T)$:
\begin{proposition}\label{prop:key_to_symplectic_char}
    With $T=(1+\sqrt yq)(1+\sqrt yq^{-1})$, we have
    \[
    \Phi_m(T)
    =
    \prod_{j=1}^m
    \sigma_j^{-1}(1+\sqrt{y}\sigma_jq)(1+\sqrt{y}\sigma_jq^{-1}).
    \]
\end{proposition}
\begin{proof}
We specialize $s$ to $\rho_j$. By the change of variables
\[
s = -\frac{1+w}{y+w},\qquad w = \frac{\sqrt{y}}{q},
\]
we can know $q$ is specialized to $-\sqrt{y}\sigma_j$ correspondingly.
By definition of $\sigma_j$, $\rho_j$ and direct computation one can verify that when $q = -\sqrt{y}\sigma_j$ there is
\[
\Phi_m(T) = 0.
\]
Thus $T = (1-y\sigma_j)(1-\sigma_j^{-1}), j=1,\ldots,m$ are roots to $\Phi_m$.
Recall that $\Phi_m$ is a monic polynomial in $T$ of degree $m$, hence we have the factorization
\[
\Phi_m(T) = \prod_{j=1}^m
\left(
    T - (1-y\sigma_j)(1-\sigma_j^{-1})
\right).
\]
Apply $T=(1+\sqrt yq)(1+\sqrt yq^{-1})$, there is 
\[
\Phi_m(T) = \prod_{j=1}^m
    \sigma_j^{-1}(1+\sqrt{y}\sigma_jq)(1+\sqrt{y}\sigma_jq^{-1}).
\]
\end{proof}
Recall in \cref{eq:diagonal_det} we have the alternative expression
\begin{align*}
\prod_{i=1}^\ell T_i^{m(\ell-1)-1}
&= \prod_{i=1}^\ell \left(
    (1+\sqrt yq_i)(1+\sqrt yq_i^{-1})
\right)^{m(\ell-1)-1}
\\
&= \det (I + \sqrt{y}U)^{m(\ell-1)-1},\\
\prod_{i=1}^\ell \Phi_m(T_i)
&=
\prod_{j=1}^m
\left(
    \sigma_j^{-\ell}
    \prod_{i=1}^\ell(1+\sqrt{y}\sigma_jq_i)(1+\sqrt{y}\sigma_jq_i^{-1})
\right)
\\
&=
\prod_{j=1}^m\sigma_j^{-\ell}\det(I + \sqrt{y}\sigma_j U).
\end{align*}
Set $L = m(\ell-1) - 1 + m = m\ell - 1$ and
\[
(a_i)_{1\leq i\leq L} = 
\left(
\underbrace{\sqrt y,\ldots,\sqrt y}_{m(\ell-1) - 1},
\sqrt y\sigma_1,\ldots,\sqrt y\sigma_m
\right),
\]
then by \cref{eq:q_final_q}, \cref{prop:Weyl_integral} and \cref{lem:dual_cauchy}
\begin{align}\label{eq:final_step_1}
Q_{\ell,k} 
&= 
\frac{(1-y)^{m^2\ell(\ell-1)/2-m\ell}}{2^\ell \ell!}\prod_{j=1}^m\sigma_j^{-\ell}
\notag
\\
&\qquad
\cdot
\ct_{\mf q}
    \left(
        \Delta_{\ell}(\mf q) \prod_{r=1}^L\prod_{i=1}^\ell (1+a_rq_i)(1+a_rq_i^{-1})
    \right)
\notag\\
&= (1-y)^{m^2\ell(\ell-1)/2-m\ell}\prod_{j=1}^m\sigma_j^{-\ell}
\int_{\usp}\prod_{r=1}^L\det(I + a_r U)\,dU\notag\\
&\equiv 
(1-y)^{m^2\ell(\ell-1)/2-m\ell}\prod_{j=1}^m\sigma_j^{-\ell}
\cdot
\prod_{1\leq i\leq j\leq L} (1 - a_ia_j)^{-1}
\pmod{y^{\ell+1}}.
\end{align}

Now we manage to relate $1-a_ia_j$ with $1-y\rho_i\rho_j$.
Let
\[
(b_i)_{1\leq i\leq L} = 
\left(
\underbrace{0,\ldots,0}_{m(\ell-1) - 1},
\rho_1,\ldots,\rho_m
\right),
\]
then
\[
a_i = \sqrt y \frac{1+b_i}{1+yb_i}.
\]
Direct computation gives
\[
1-a_ia_j = \frac{(1-y)(1-yb_ib_j)}{(1+yb_i)(1+yb_j)},
\]
then
\[
\begin{aligned}
\prod_{1\leq i\leq j\leq L} (1-a_ia_j)^{-1}
&= (1-y)^{-\binom{L+1}{2}}\prod_{i=1}^L (1+yb_i)^{m\ell}
\prod_{1\leq i\leq j\leq L} (1-yb_ib_j)^{-1}
\\
&= (1-y)^{-\binom{L+1}{2}}\prod_{j=1}^m (1+y\rho_j)^{m\ell}
\prod_{1\leq i\leq j\leq m} (1-y\rho_i\rho_j)^{-1}.
\end{aligned}
\]
Substituting into \cref{eq:final_step_1} we get
\begin{align}\label{eq:last_identity_1}
Q_{\ell,k} &\equiv 
\left(
    \frac{1}{(1-y)^{\binom{m+1}{2}}}
    \prod_{j=1}^m \frac{(1+y\rho_j)^{m+1}}{1+\rho_j}
\right)^\ell\notag
\\
&\cdot\prod_{1\leq i\leq j\leq m} (1-y\rho_i\rho_j)^{-1}
\pmod{y^{\ell+1}}.
\end{align}
Since constant terms of $(1-y)^{\binom{m+1}{2}}$ and $\prod_{j=1}^m (1+y\rho_j)^{m+1}(1+\rho_j)^{-1}$ are both $1$, we can conclude from \cref{eq:last_identity_2} that 
\[
(1-y)^{\binom{m+1}{2}} = \prod_{j=1}^m \frac{(1+y\rho_j)^{m+1}}{1+\rho_j}.
\]
Therefore, according to \cref{eq:last_identity_1}
\begin{equation}\label{eq:final_identity}
Q_{\ell,k} \equiv \prod_{1\leq i\leq j\leq m} (1-y\rho_i\rho_j)^{-1}
\pmod{y^{\ell+1}}.
\end{equation}
Since $x=-y+O(y^2)$, the $x$-adic and $y$-adic topologies coincide under the identification $\QQ[[x]]\cong\QQ[[y]]$. Passing to the limit as $\ell\to\infty$ in \cref{eq:final_identity}, we have the desired identity
\[
\frac{Z_{\hat S,k}}{Z_{S,k}} = \lim_{\ell\to\infty} Q_{\ell,k} = \prod_{1\leq i\leq j\leq m} (1-y\rho_i\rho_j)^{-1}.
\]
This completes the proof of \cref{thm:blowup}.

\appendix
\section{Pushforward Formulas for Derived Grassmannians}
\label{sec:appendix}

Let $X$ be a smooth projective variety, and let $\mathcal{E}$ be a perfect complex on $X$ with virtual rank $r$ and Tor-amplitude contained in $[-1, 0]$. Let
\[
p: G = \Gr(\mathcal{E}, d) \to X
\]
be the derived Grassmannian of locally free quotients of $\mathcal{E}$ of rank $d$ introduced in \cite{jiangDerivedGrassmanniansDerived2023}, and let $\mathcal{W}$ be the universal quotient bundle.

Let $G^\cl$ be the classical truncation of $G$.
We define the virtual pushforward
\[
    p_*^{\mathrm{vir}} \colon
    H^i(G^\cl, \QQ) \longrightarrow H^{i-2d(r-d)}(X, \QQ)
\]
by
\[
    p_*^{\mathrm{vir}}(\alpha)\cap[X]
    =
    p_*\bigl(\alpha\cap[G]^{\mathrm{vir}}\bigr),
\]
where $[G]^\vir \in H_{2\dim X+2d(r-d)}(G^\cl,\mathbb Q)$ denotes the image of cycle class map of the virtual fundamental class
and $p_*$ on the right-hand side is the usual
proper pushforward on rational homology.

Define $h_j(\cal{E})$ by
\[
\sum_{j\geq 0} h_j(\cal{E}) z^j = c_{-z}(\cal E)^{-1},
\]
where $c_z(\cal E)$ is the  Chern polynomial of $\cal E$, with $h_j(\cal E) = 0$ for $j<0$. For any integer sequence $\mu=(\mu_1,\ldots,\mu_d)$,
we define the generalized Schur class of $\mathcal E$ by
\[
s_\mu(\cal E) = \det(h_{\mu_i - i + j}(\cal E))_{1\leq i,j\leq d}.
\]
If $\cal E$ is a vector bundle of rank $r\geq d$,
the classical pushforward formula for Schur classes
on Grassmannian bundles extends to generalized Schur
classes:
\[
    p_*s_\mu(\cal W)
    =s_{(\mu_1+d-r,\ldots,\mu_d+d-r)}(\cal E).
\]
Indeed, setting $a_i=\mu_i+d-i$, the identity reads
\[
    p_*\det(h_{a_i-d+j}(\cal W))_{1\leq i,j\leq d}
    =\det(h_{a_i-r+j}(\cal E))_{1\leq i,j\leq d}.
\]
Since $r\geq d$, both sides vanish if some $a_i$
is negative or if two of the $a_i$ coincide.
Otherwise, arranging the $a_i$ in decreasing order
reduces the identity to the case of a partition,
with the same sign on both sides.

We can describe the virtual pushforward $p_*^\vir$ as follows.
\begin{proposition}[Pushforward formula, Schur class form]\label{prop:gysin-schur}
For any integer partition $\lambda$ with $\ell(\lambda)\leq d$, the following formula follows from the pushforward formula for Schur classes on Grassmannian bundles
\cite[Section~2.4]{jiangChowTheoryQuot2025}:
\begin{equation}\label{eq:gysin-schur}
p_*^\vir (s_\lambda(\cal W)) = s_{\lambda + (d-r)^d}(\cal E),
\end{equation}
where $\lambda$ is padded with zeros to have length $d$, and 
\[
\lambda + (d-r)^d = (\lambda_1 + d - r, \ldots, \lambda_d + d - r).
\]
\end{proposition}
\begin{proof}
    If $\cal{E}$ is a vector bundle, then the formula follows from the pushforward formula for Schur classes on Grassmannian bundles \cite[Section~2.4]{jiangChowTheoryQuot2025}. 
    
    In general, we can take a two-term locally free resolution of $\cal E : [A\to B]$ and consider the projection
    \[
    q: \Gr(B, d)\to X.\] 
    Let $\cal W_B$ be the universal quotient bundle of $\Gr(B,d)$, then 
    \[
    p_*^\vir(s_\lambda(\cal W)) = q_*(s_\lambda(\cal W_B) c_{top} (A^\vee \otimes \cal W_B)).
    \]
    Let $\alpha_i, v_i$ be the Chern roots of $A, \cal W_B$ respectively. Then we have
    \[
    s_\lambda(\cal W_B) c_{top} (A^\vee \otimes \cal W_B) = 
    \frac{\det(v_i^{\lambda_j + d - j})_{1\leq i,j\leq d}}{\det(v_i^{d-j})_{1\leq i,j\leq d}} \prod_{i=1}^d \prod_{j=1}^{\rk A} (v_i - \alpha_j).
    \]

    For each $i$, we have
\[
    \prod_{j=1}^{\rk A}(v_i-\alpha_j)
    =\sum_{\ell=0}^{\rk A}
    (-1)^\ell c_\ell(A)v_i^{\rk A-\ell}.
\]
Transposing both determinants, we obtain
\begin{align*}
& s_\lambda(\cal W_B)c_{\mathrm{top}}(A^\vee\otimes\cal W_B)\\
&=\frac{\det(v_j^{\lambda_i+d-i})}
         {\det(v_j^{d-i})}
    \prod_{j=1}^d\prod_{k=1}^{\rk A}(v_j-\alpha_k)\\
&=\frac{
    \det\left(
        v_j^{\lambda_i+d-i}
        \prod_{k=1}^{\rk A}(v_j-\alpha_k)
    \right)}
    {\det(v_j^{d-i})}\\
&=\frac{
    \det\left(
        \sum_{\ell=0}^{\rk A}(-1)^\ell c_\ell(A)
        v_j^{\lambda_i+d-i+\rk A-\ell}
    \right)}
    {\det(v_j^{d-i})}\\
&=\sum_{\ell_1,\ldots,\ell_d=0}^{\rk A}
    \left(\prod_{i=1}^d(-1)^{\ell_i}c_{\ell_i}(A)\right)
    \frac{
        \det(v_j^{\lambda_i+d-i+\rk A-\ell_i})
    }{\det(v_j^{d-i})}.
\end{align*}
Applying the classical pushforward formula termwise, and using
$r=\rk B-\rk A$, we obtain
\begin{align*}
& q_*\bigl(s_\lambda(\cal W_B)
    c_{\mathrm{top}}(A^\vee\otimes\cal W_B)\bigr)\\
&=\sum_{\ell_1,\ldots,\ell_d=0}^{\rk A}
    \left(\prod_{i=1}^d(-1)^{\ell_i}c_{\ell_i}(A)\right)
    \det\left(
        h_{\lambda_i+\rk A-\ell_i+d-\rk B-i+j}(B)
    \right)\\
&=\sum_{\ell_1,\ldots,\ell_d=0}^{\rk A}
    \left(\prod_{i=1}^d(-1)^{\ell_i}c_{\ell_i}(A)\right)
    \det\left(
        h_{\lambda_i+d-r-i+j-\ell_i}(B)
    \right)\\
&=\det\left(
    \sum_{\ell=0}^{\rk A}(-1)^\ell c_\ell(A)
    h_{\lambda_i+d-r-i+j-\ell}(B)
    \right)_{1\leq i,j\leq d}.
\end{align*}

    Since $c_{-z}(\cal E)^{-1} = c_{-z}(A)\cdot c_{-z}(B)^{-1}$, there is 
    \[
    h_j(\cal E) = \sum_{\ell=0}^{\rk A}(-1)^\ell c_\ell(A)h_{j-\ell}(B),
    \]
    therefore we have 
    \[
    q_*(s_\lambda(\cal W_B) c_{top} (A^\vee \otimes \cal W_B)) = \det(h_{\lambda_i+d-r-i+j}(\cal E))_{1\leq i,j\leq d} = s_{\lambda + (d-r)^d}(\cal E).
    \]
\end{proof}
The following residue form of the formula
was also obtained by Yu Zhao (unpublished).
\begin{proposition}[Pushforward formula, residue form]\label{prop:gysin-residue}
For any symmetric polynomial $F$ in the Chern roots $v_1, \ldots, v_d$ of $\cal W$, we have
\begin{equation}\label{eq:gysin-residue}
p_*^\vir F(\cal W) = \frac{1}{d!} \res_{\mf v} F(\mf v) \prod_{1\leq i\neq j \leq d} (v_{i} - v_{j})\prod_{i=1}^d 
\frac{v_i^{-r}}{c_{-1/{v_i}}(\cal E)}d\mf v,
\end{equation}
where $\mf v=(v_1,\ldots,v_d)$ and 
\[
\res_{\mf v} F(\mf v) d\mf v:= \coeff_{v_1^{-1}\cdots v_d^{-1}} F(\mf v).
\]
\end{proposition}
\begin{proof}
    Since Schur polynomials form a basis of the ring of symmetric polynomials, it suffices to verify the formula for $F = s_\lambda$. In this case, the formula follows from \cref{prop:gysin-schur}.

  In fact,   when $F = s_\lambda$, the right-hand side of \eqref{eq:gysin-residue} can be computed as follows:
    \begin{align*}
        &\frac{1}{d!} \res_{\mf v} s_\lambda(v_1, \ldots, v_d) \prod_{1\leq i\neq j \leq d} (v_{i} - v_{j})
        \prod_{i=1}^d\sum_{j\geq 0} h_j(\cal E) v_i^{-j-r} d\mf v\\
        &= \frac{1}{d!} \res_{\mf v} \det(v_i^{\lambda_j + d - j})_{1\leq i,j\leq d} 
        \det(v_i^{j-1})_{1\leq i,j\leq d} 
        \prod_{i=1}^d\sum_{j\geq 0} h_j(\cal E) v_i^{-j-r}d\mf v\\
        &= \det(\res_{v} \sum_{\ell\geq 0} h_\ell(\cal E) v^{\lambda_i + d - i +j - 1 - \ell - r}dv)_{1\leq i,j\leq d}\\
        &= \det(h_{\lambda_i + d - i + j - r}(\cal E))_{1\leq i,j\leq d}\\
        &= s_{\lambda + (d-r)^d}(\cal E).
    \end{align*}
    Here we use the fact that 
    \[
    s_\lambda(v_1, \ldots, v_d) = \det(v_i^{\lambda_j + d - j})_{1\leq i,j\leq d} / \det(v_i^{d-j})_{1\leq i,j\leq d}
    \]
    and Andréief formula to expand the residue of a determinant.
\end{proof}

\ifmanuscriptcites
  \bibliographystyle{mathalpha}
  \bibliography{references,references-extra}
\fi
\end{document}